\documentclass{article}
\usepackage{graphicx,bm,url,amssymb,amsmath,hyperref,color}
\usepackage{geometry}

\def\no{\noindent}
\def\pmatrix{\left(\begin{array}}
\def\endpmatrix{\end{array}\right)}
\def\NN{\mathbb{N}}

\def\RR{\mathbb{R}}

\def\B{{\cal B}}
\def\C{{\cal C}}

\def\dd{\mathrm{d}}

\def\ii{\mathrm{i}}

\newtheorem{theo}{Theorem}
\newtheorem{lem}{Lemma}
\newtheorem{cor}{Corollary}
\newtheorem{rem}{Remark}

\def\proof{\noindent\underline{Proof}\quad}
\def\QED{\mbox{$\hfill{}~ \Box$}}%$\flush{}$\mbox{~$\Box{~}$}}

\def\aa{{\alpha}}

\def\cpr{$^\copyright\,$}
\def\tol{\mbox{\em tol}}

\def\fhbvm{{\tt fhbvm\_auto}}
\def\espo#1{^{(#1)}}
\def\hgam{{\hat\gamma}}
\def\tol{{\rm tol}}

\begin{document}

\title{Spectrally accurate Fractional HBVMs with automatic mesh selection and efficient memory evaluation}

\author{%\normalsize
Luigi Brugnano\,\footnote{Dipartimento di Matematica e Informatica ``U.\,Dini'', 
             Universit\`a di Firenze,  Italy,~    \url{luigi.brugnano@unifi.it}} %\quad   \url{https://orcid.org/0000-0002-6290-4107}}
   \and  %\normalsize 
Gianmarco Gurioli\,\footnote{Dipartimento di Matematica e Informatica ``U.\,Dini'',
             Universit\`a di Firenze,  Italy, ~ \url{gianmarco.gurioli@unifi.it}} %  \quad \url{https://orcid.org/0000-0003-0922-8119}}
     \and %\normalsize 
Felice Iavernaro\,\footnote{Dipartimento di Matematica, 
           Universit\`a di Bari Aldo Moro, Italy, ~ \url{felice.iavernaro@uniba.it}} %\quad \url{https://orcid.org/0000-0002-9716-7370}}
     \and  %\normalsize 
Mikk Vikerpuur\,\footnote{Institute of Mathematics and Statistics, 
           University of Tartu, Estonia, ~ \url{mikk.vikerpuur@ut.ee}} %\quad  \url{https://orcid.org/0000-0002-5761-0374}}   
            }

\maketitle

%\vspace{-.5cm}
\begin{abstract} 
In this paper, we present a new Matlab\cpr code, \fhbvm, implementing an automatic mesh selection strategy for a spectrally accurate method in the class of Fractional HBVMs (FHBVMs). These are Runge-Kutta-type methods recently devised for the numerical solution of initial value problems for fractional differential equations (FDEs) of Caputo type. The proposed strategy is designed to cope with the possible lack of regularity at the initial point by automatically combining, when needed, an initial graded mesh with a subsequent uniform one. The theoretical analysis supporting the proposed strategy is provided, along with an efficient procedure for evaluating the associated memory term. Several numerical comparisons with existing Matlab\cpr codes are reported to illustrate the effectiveness of the new implementation.

\medskip
\no{\bf Keywords:} Fractional Differential Equations, FDEs, Caputo derivative, Fractional HBVMs, FHBVMs, spectral methods, graded meshes, automatic mesh selection.

\medskip
\no{\bf MSC:}  34A08, 65R20, 65-04, 65L05.
\end{abstract}

\section{Introduction} 

The numerical solution of Fractional Differential Equations (FDEs) has been actively investigated in the last decades, due to their importance in several applications (we refer, e.g., to \cite{BDST2012,Mag2012,Ma2010,Pod99,West2016}). As nonlocal operators, fractional derivatives intrinsically capture memory and hereditary effects, making them well-suited for modeling across different fields (see, e.g., the monographs \cite{BDST2012, Pod99, West2016} for comprehensive overviews). Classical applications include the study of viscoelastic materials, wave propagation in dissipative media, and anomalous diffusion processes, such as those observed in nuclear magnetic resonance (see, e.g., \cite{Mag2012, Ma2010}). In particular, we shall here consider initial value problems for FDEs of Caputo type,\footnote{For the sake of completeness, we mention that the methods here considered can be also applied for solving {\em fractional terminal value problems}, i.e., FDEs with the conditions given at the end of the time interval \cite{BGI2025_1}.} 
\begin{equation}\label{ivp}
y\espo\aa(t) = f(y(t)), \qquad t\in[0,T], \qquad y\espo i(0)=y_0^i\in\RR^m, \quad i=0,\dots,\ell-1\equiv \lceil\aa\rceil-1.
\end{equation}
In the above equation, it is assumed that $\aa>0$, $\aa\notin\NN$, $f:\RR^m\rightarrow\RR^m$ is sufficiently regular, and $y\espo\aa(t)$, assuming $y\in AC^\ell[0,T]$ (i.e., $y\espo{\ell-1}$ is absolutely continuous), is the Caputo fractional derivative of $y$,
$$ y\espo\aa(t) = \frac{1}{\Gamma(\ell-\aa)}\int_0^t(t-x)^{\ell-\aa-1}y\espo\ell(x)\dd x.$$
 In \eqref{ivp}, in order to simplify the notation, we do not include the explicit dependence of $f$ on $t$, which may be formally included in the state vector $y$. Anyway, all the subsequent formulas can be readily extended to the non-autonomous case.

Because of the importance of such problems, a number of numerical methods have been devised (see, e.g., \cite{Die2010,Die04,Die05,FPV2023,Garr11,Li16,LS2018,Lub85,PT2014,PTV2017,Sha06,Sty17}, to mention a few). 
A first class of methods rests on the Volterra integral formulation of the problem, relying on product-integration and fractional linear multistep methods. These include the fractional Adams methods,  for which a detailed error analysis is available \cite{Die04}, and the fractional linear multistep methods based on convolution quadrature, introduced in \cite{Lub85}, as a fractional generalization of the corresponding methods for ODEs. Among them, the fractional trapezoidal rule and related schemes are discussed in
\cite{Garr11}, while fast and memory saving convolution quadratures are proposed in \cite{Sha06}. 
A broad survey of the algorithms available for the fractional calculus is given in \cite{Die05}, while a systematic, application-oriented treatment of the analysis of Caputo-type FDEs is provided in \cite{Die2010}.
A major difficulty in the numerical solution of FDEs is the possible lack of regularity of the solution at the initial time. Indeed, even for a smooth vector field, the solution may exhibit fractional-power terms near the origin. Consequently, the vector field evaluated along the solution may also have reduced temporal regularity. This feature may cause a substantial deterioration in the convergence order of numerical methods designed for smooth solutions. Several strategies have been developed to cope with this difficulty, including non uniform and  graded meshes, both in finite difference schemes \cite{Li16, Sty17} and in collocation methods  \cite{FPV2023,LS2018, PT2014, PTV2017}, starting corrections, and suitable smoothing transformations to regularize the solution.
 Concurrently, corresponding software packages have been made available online. To start with, \cite{Garr18} presents a set of Matlab$^\copyright$ routines based on product-integration rules and fractional linear multistep methods, 
devised for FDEs, multi-term FDEs and multi-order systems. Moreover, in the last few years the class of Runge-Kutta-type methods named {\em Fractional HBVMs (FHBVMs)} has been defined \cite{BBBI2024,BGIV2026,BGIV2025}, and two Matlab\cpr codes, named {\tt fhbvm} \cite{BGI2024,BGI2025} and {\tt fhbvm2} \cite{BGIV2026} have been released and made available at \cite{fhbvm}.\footnote{A multi-order version of the codes, named {\tt fhbvm2\_2}  \cite{BGIV2025}, is also available at the same website.} 
Their effectiveness has been demonstrated through extensive comparisons with existing Matlab\cpr solvers on the benchmark problems collected in the FDE-Testset \cite{FDETestset}. 
The original code {\tt fhbvm} automatically selects either a uniform or a geometrically graded mesh over the whole integration interval. However, a purely graded mesh may become unnecessarily expensive when the initial nonsmoothness is followed by a persistent oscillatory regime. This difficulty motivated the development of the code {\tt fhbvm2}, which combines an initial graded mesh with a subsequent uniform one, although the parameters of the graded portion must be specified by the user. The aim of the present paper is to overcome this limitation by providing an automatic mixed-mesh strategy, together with a more efficient evaluation of the associated memory term.

With this premise, in Section~\ref{fhbvm_sec} we recall the main facts about FHBVMs. In Section~\ref{appros} we give an analysis of the spectral accuracy of the methods. This analysis, in turn, provides full details for the practical implementation of the automatic mixed stepsize strategy, which is described in the same section. This has  led to a new Matlab\cpr code named \fhbvm, having a very simple interface: for this reason, it replaces both {\tt fhbvm} and {\tt fhbvm2}. Some numerical tests, showing the efficiency of the new code, are then reported in Section~\ref{numtest}. At last, some conclusions are given in Section~\ref{fine}. 

\section{Fractional HBVMs (FHBVMs)}\label{fhbvm_sec}

To begin with, it is well known that, under suitable regularity assumptions on $f$ (at least Lipschitz-continuous under suitable regularity hypotheses), problem \eqref{ivp} is equivalent to the Volterra equation

\begin{eqnarray}\nonumber
y(t) &=& \,T_\ell(t)+I^\aa y\espo\aa(t) \,= \, T_\ell(t) + I^\aa f(y(t)) \\
&\equiv& \sum_{i=0}^{\ell-1} \frac{t^i}{i!}y_0^i ~ + ~ \frac{1}{\Gamma(\aa)}\int_0^t (t-x)^{\aa-1}f(y(x))\dd x, \qquad t\in[0,T],\label{ivpV}
\end{eqnarray} 
with $I^\aa f(y(t))$ the corresponding Riemann-Liouville integral. Next, assume that a suitable mesh 
\begin{equation}\label{mesh}
0=t_0<t_1<\ldots<t_N=T, \qquad t_n = t_{n-1}+h_n, \qquad n=1,\dots,N,
\end{equation}
is given, and let us denote 
\begin{equation}\label{restrict}
y_n(ch_n) \,=\, y(t_{n-1}+ch_n), \qquad c\in[0,1], \qquad n=1,\dots,N,
\end{equation}
the restriction of the solution over the $n$-th subinterval. Consequently, problem \eqref{ivp} can be formally rewritten as
\begin{eqnarray}\label{ivpn}
y_n\espo\aa(ch_n)&=& f(y_n(ch_n)), \qquad c\in[0,1], \qquad  n=1,\dots,N,\\
y_1\espo i(0) &=& y_0^i, \qquad i=0,\dots,\ell-1,\nonumber
\end{eqnarray}
where, according to \eqref{restrict}, ~$y_n\espo\aa(ch_n) ~:=~ y\espo\aa(t_{n-1}+ch_n)$.

The next step consists in the expansion of the local vector fields in \eqref{ivpn} along the Jacobi orthonormal polynomial basis
\begin{equation}\label{Pj}
P_i\in\Pi_i, \qquad \int_0^1 \omega(c) P_i(c)P_j(c)\dd c = \delta_{ij}, \qquad i,j=0,1,\dots, \qquad \omega(c)=\aa(1-c)^{\aa-1},
\end{equation}
naturally induced by the problem at hand (in fact, $\aa$ is the order of the fractional derivative), having set, as usual, $\Pi_i$ the vector space of polynomials of degree at most $i$, and $\delta_{ij}$ the Kronecker symbol. In so doing, we can formally recast \eqref{ivpn} as:
\begin{eqnarray}\label{ivpn1}
y_n\espo\aa(ch_n)&=& \sum_{j\ge0} P_j(c)\gamma_j(y_n), \qquad c\in[0,1],  \qquad n=1,\dots,N,\\
y_1\espo i(0) &=& y_0^i, \qquad i=0,\dots,\ell-1, \nonumber
\end{eqnarray}
with the Fourier coefficients given by
\begin{equation}\label{gamj}
\gamma_j(y_n) \,=\, \int_0^1 \omega(\tau) P_j(\tau) f(y_n(\tau h_n))\dd \tau, \qquad j=0,1,\dots.
\end{equation}

A piecewise approximation $\sigma(t)\approx y(t)$, whose restriction over $[t_{n-1},t_n]$ will be denoted by $\sigma_n(ch_n)$, $c\in[0,1]$, according to \eqref{restrict}, is then obtained by truncating the infinite series in \eqref{ivpn1} to finite sums with $s$ terms:
\begin{eqnarray}\label{ivpn2}
\sigma_n\espo\aa(ch_n)&=& \sum_{j=0}^{s-1} P_j(c)\gamma_j(\sigma_n), \qquad c\in[0,1], \qquad n=1,\dots,N,\\
\sigma_1\espo i(0) &=& y_0^i, \qquad i=0,\dots,\ell-1,\nonumber
\end{eqnarray}
with the Fourier coefficients $\gamma_j(\sigma_n)$ still defined by (\ref{gamj}) upon formally replacing $y_n$ by $\sigma_n$. Further, the approximation, for a suitable $k\ge s$, 
\begin{equation}\label{GJ}
\gamma_j(\sigma_n) \,\approx\, \sum_{i=1}^k b_i P_j(c_i) f(\sigma_n(c_ih_n)) \,=:\,\hgam_j^n,\qquad j=0,\dots,s-1,
\end{equation}
with $(b_i,c_i)$ the weights and nodes of the order $2k$ Gauss-Jacobi quadrature defined at the zeros of $P_k(c)$, results in a {\em Fractional HBVM (FHBVM)} with parameters $(k,s)$, in short FHBVM$(k,s)$.

\begin{rem}
In particular, it can be shown that, in the case $k=s$, the resulting FHBVM$(s,s)$ becomes the collocation method at the Gauss-Jacobi abscissae \cite{BGIV2026}.
\end{rem}

\begin{rem}\label{fhbvm}
The name FHBVM derives from the fact that, when $\aa=1$, the polynomials \eqref{Pj} reduce to the Legendre polynomials, and the resulting methods are named HBVM$(k,s)$, a class of energy-conserving Runge-Kutta methods for the efficient numerical solution of Hamiltonian dynamical systems \cite{book}.
\end{rem} 

For the sake of brevity, hereafter we shall denote by $\sigma(t)$ both the piecewise approximation \eqref{ivpn2}, and the one corresponding to the  approximate Fourier coefficients $\{\hgam_j^n\}$.

\subsection{Implementation details}\label{imple}

We conclude this section by deriving the expression of the discrete problem to be solved at each time step. Consequently, we want to compute $\sigma_n(c_ih_n)$, $i=1,\dots,k$, assuming that the previous approximations, $\sigma_1,\dots,\sigma_{n-1}$, have already been computed. From \eqref{ivpV} and \eqref{ivpn2}-\eqref{GJ}, and setting
$$T_\ell^n(ch_n) ~:=~ T_\ell(t_{n-1}+ch_n), \qquad c\in[0,1],$$
one then obtains:

\begin{eqnarray*}\nonumber
\lefteqn{
\sigma_n(c_ih_n)~\equiv~\sigma(t_{n-1}+c_ih_n)  ~=~ T_\ell(t_{n-1}+c_ih_n) + I^\aa\sigma\espo\aa(t_{n-1}+c_ih_n)}\\
&=& T_\ell(t_{n-1}+c_ih_n)+\frac{1}{\Gamma(\aa)}\int_0^{t_{n-1}+c_ih_n}(t_{n-1}+c_ih_n-x)^{\aa-1}\sigma\espo\aa(x)\dd x\\ \nonumber
&=& T_\ell^n(c_ih_n) +  \sum_{\nu=1}^{n-1} \frac{h_\nu^\aa}{\Gamma(\aa)} \int_0^1\left(\frac{t_{n-1}-t_{\nu-1}+c_ih_n}{h_\nu}-\tau\right)^{\aa-1}\sigma_\nu\espo\aa(\tau h_\nu)\dd \tau\\ \nonumber
&&~+~
\frac{h_n^\aa}{\Gamma(\aa)}\int_0^{c_i} (c_i-\tau)^{\aa-1}\sigma_n\espo\aa(\tau h_n)\dd\tau\\ \nonumber
&=&T_\ell^n(c_ih_n)+\sum_{\nu=1}^{n-1} \frac{h_\nu^\aa}{\Gamma(\aa)} \int_0^1\left(\frac{t_{n-1}-t_{\nu-1}+c_ih_n}{h_\nu}-\tau\right)^{\aa-1}
\sum_{j=0}^{s-1}P_j(\tau)\sum_{\iota=1}^k b_\iota P_j(c_\iota)f(\sigma_\nu(c_\iota h_\nu))\dd \tau\\ \nonumber
&&~+~\frac{h_n^\aa}{\Gamma(\aa)}\int_0^{c_i}(c_i-\tau)^{\aa-1}\sum_{j=0}^{s-1}P_j(\tau)\sum_{\iota=1}^k b_\iota P_j(c_\iota)f(\sigma_n(c_\iota h_n))\dd\tau,
\qquad i=1,\dots,k.
\end{eqnarray*}
Consequently, by setting
\begin{eqnarray}\label{Innuj}
I_{n,\nu,j}^\aa(c) &:=& \frac{1}{\Gamma(\aa)}\int_0^1\left(\frac{t_{n-1}-t_{\nu-1}+ch_n}{h_\nu}-\tau\right)^{\aa-1}P_j(\tau)\dd\tau,\qquad c\in[0,1],\\[2mm]
&&j=0,\dots,s-1,\qquad \nu=1,\dots,n-1, \qquad n=1,\dots,N, \nonumber
\end{eqnarray}
one obtains:
 \begin{eqnarray}\nonumber
\sigma_n(c_ih_n)&=& T_\ell^n(c_ih_n) + \sum_{\nu=1}^{n-1} h_\nu^\aa\sum_{j=0}^{s-1} I_{n,\nu,j}^\aa(c_i) \sum_{\iota=1}^k b_\iota P_j(c_\iota)f(\sigma_\nu(c_\iota h_\nu)) \\ \nonumber
&&~+~ h_n^\aa\sum_{j=0}^{s-1} I^\aa P_j(c_i) \sum_{\iota=1}^k b_\iota P_j(c_\iota)f(\sigma_n(c_\iota h_n))\\ 
&=& \phi_n(c_i) + h_n^\aa\sum_{j=0}^{s-1} I^\aa P_j(c_i) \sum_{\iota=1}^k b_\iota P_j(c_\iota)f(\sigma_n(c_\iota h_n)), \qquad i=1,\dots,k, \label{sigi}
\end{eqnarray}
having set the {\em memory term}
\begin{equation}\label{mem}
\phi_n(c) ~:=~ T_\ell^n(ch_n) + \sum_{\nu=1}^{n-1} h_\nu^\aa\sum_{j=0}^{s-1} I_{n,\nu,j}^\aa(c) \sum_{\iota=1}^k b_\iota P_j(c_\iota)f(\sigma_\nu(c_\iota h_\nu)), \qquad c\in[0,1].
\end{equation}
Once the system of $k$ equations \eqref{sigi} has been solved, considering that the Riemann-Liouville integral of $P_j$ satisfies
$$I^\aa P_j(1) ~=~ \frac{\delta_{j0}}{\Gamma(\aa+1)},$$ 
one obtains that the approximation at ~$t_n = t_{n-1}+h_n$~ is given by
\begin{equation}\label{new0}
\sigma(t_n) ~\equiv~ \sigma_n(h_n) ~=~ \phi_n(1) + \frac{h_n^\aa}{\Gamma(\aa+1)}\sum_{i=1}^k b_i f(\sigma_n(c_ih_n)).
\end{equation}

Alternatively (see \cite{BBBI2024,BGI2024,BGIV2026}), one may cast the discrete problem in terms of the $s$ approximate Fourier coefficients \eqref{GJ}. In fact, the memory term \eqref{mem} can also be rewritten as
$$\phi_n(c) ~=~ T_\ell^n(ch_n) + \sum_{\nu=1}^{n-1} h_\nu^\aa\sum_{j=0}^{s-1} I_{n,\nu,j}^\aa(c)\hgam_j^\nu,$$
so that, see \eqref{sigi},
\begin{equation}\label{sigi1}
\sigma_n(c_ih_n) ~=~ \phi_n(c_i) + h_n^\aa\sum_{j=0}^{s-1} I^\aa P_j(c_i)\hgam_j^n, \qquad i=1,\dots,k.
\end{equation}
Consequently, from \eqref{GJ} and (\ref{sigi1}), one derives
\begin{equation}\label{gamj1}
\hgam_j^n ~=~ \sum_{i=1}^k b_i P_j(c_i) f\left(\phi_n(c_i)+h_n^\aa\sum_{\iota=0}^{s-1} I^\aa P_\iota(c_i)\hgam_\iota^n\right), \qquad j=0,\dots,s-1,\end{equation}
with the new approximation given by
\begin{equation}\label{new}
\sigma(t_n) ~\equiv~ \sigma_n(h_n) ~=~ \phi_n(1) +\frac{h_n^\aa}{\Gamma(\aa+1)}\hgam_0^n,
\end{equation}
which is equivalent to \eqref{new0}. We refer to \cite[Section\,3.4]{BGI2024}, for the efficient iterative solution of \eqref{gamj1}.

\begin{rem}\label{kges}
Considering that $k\ge s$, it is clear that solving \eqref{gamj1} is in general more convenient than solving \eqref{sigi}. For additional details, see \cite{BBBI2024,BGI2024}.
\end{rem}

\begin{rem}\label{Jjrem}
It is worth mentioning that (see \eqref{Innuj})
\begin{equation}\label{Innuj1}
I_{n,\nu,j}^\aa(c) ~=~ J_j^\aa\left(\frac{t_{n-1}-t_{\nu-1}+ch_n}{h_\nu}\right)
\end{equation}
with 
\begin{equation}\label{Jj}
J_j^\aa(x) ~=~ \frac{1}{\Gamma(\aa)}\int_0^1(x-\tau)^{\aa-1}P_j(\tau)\dd\tau,\qquad x\ge 1.
\end{equation}
For the efficient evaluation of $J_j^\aa(x)$, as well as that of the Riemann-Liouville integrals $I^\aa P_j(c)$, we refer to \cite[Section\,3.2]{BGI2024}.
Moreover, we observe that, in the case of a purely  uniform mesh, ~$h_n = h$,~ \eqref{Innuj} simplifies to
\begin{equation}\label{Innuj_h}
I_{n,\nu,j}^\aa(c) ~=~ \frac{1}{\Gamma(\aa)}\int_0^1(n-\nu+c-\tau)^{\aa-1}P_j(\tau)\dd\tau ~\equiv~ J_j^\aa(n-\nu+c).
\end{equation}
Similarly, in the case of a purely graded mesh
~$h_n = h_1 r^{n-1}$, ~$r>1$,~ one has:
\begin{equation}\label{Innuj_hn}
I_{n,\nu,j}^\aa(c) ~=~ \frac{1}{\Gamma(\aa)}\int_0^1\left(\frac{r^{n-\nu}-1}{r-1} +cr^{n-\nu}-\tau\right)^{\aa-1}P_j(\tau)\dd\tau ~\equiv~ 
J_j^\aa\left(\frac{r^{n-\nu}-1}{r-1}+cr^{n-\nu}\right).
\end{equation}
Consequently, both \eqref{Innuj_h} and \eqref{Innuj_hn} do depend on the {\em difference} $n-\nu$, rather than on $n$ and $\nu$ \cite{BGI2024}, so that an underlying convolutional structure exists for both uniform and graded meshes.
Conversely, in the case of a {\em mixed mesh} combining an initial graded mesh and a subsequent uniform one, this is no more true, in general (see, e.g., \cite[Section\,5]{BGIV2026}): we shall deal with this matter later, in Section~\ref{mterm}.
\end{rem}

\section{The mixed stepsize selection}\label{appros}

In the sequel, we shall consider the case of a uniform grid \eqref{mesh}:
\begin{equation}\label{h}
t_n = nh, \qquad n=0,\dots,N, \qquad h = \frac{T}N.
\end{equation}
However, as is well known, owing to the fractional-power terms that may occur in the solution near the initial point, the vector field evaluated along the solution may exhibit reduced temporal regularity. To cope with this difficulty, we consider an {\em additional}  geometrically graded mesh over the first subinterval ~$[t_0,t_1]\equiv [0,h]$, 
\begin{equation}\label{grad}
t_{1i} = t_{1,i-1}+h_{1i}, \qquad h_{1i} = r^{i-1}h_{11}, \qquad i=1,\dots,\nu, \qquad t_{10}=0,
\end{equation}
where $r>1$, $\nu$, and $h_{11}$ are chosen such that
\begin{equation}\label{grad1}
h_{11}\frac{r^\nu-1}{r-1} ~=~ t_1~\equiv~ h.
\end{equation}
In particular, according to \cite[Section\,7]{BGIV2026}, the choice $r=2$ is considered. Concerning the choice of $h_{11}$ and $\nu$, we shall take into account the following result.

\begin{theo}\label{erroth}
Under regularity assumptions on $f$, the maximum global error, 
$$E ~:=~ \max_n \|y(t_n)-\sigma(t_n)\|,$$ of an FHBVM$(k,s)$, $k\ge s$, solving \eqref{ivp} on the {\em mixed mesh} \eqref{h}--\eqref{grad1}, is bounded by
\begin{equation}\label{E}
E ~\le~ O(h_{11}^{\aa+\tilde\aa}) + O(h^{s+\tilde\aa-1}), \qquad \tilde\aa=\min\{\aa,1\}.
\end{equation}
\end{theo}
\proof See \cite{BGIV2025}.\,\QED\bigskip

In light of \eqref{E}, we choose, at first, a tentative value $h_{11}^0$ s.t., for the error tolerance
\begin{equation}\label{tol}
\varepsilon ~=~ \max\left\{1,\,\max_{i=0,\dots,\ell-1}\|y_0^i\|\right\}\cdot\,\min\{ u,\, h^{s+\tilde\aa-1}\},
\end{equation}
being $u$ the machine epsilon, 
\begin{equation}\label{h110}
h_{11}^0 = \varepsilon^{1/(2\cdot\tilde\aa)}.
\end{equation}
The aim of this choice is that of having the two terms at the r.h.s. in \eqref{E} of the same order of magnitude, that is the prescribed accuracy level $\varepsilon$, according to the spectral-in-time approach. Next, the number of mesh-points $\nu$ is chosen according to (recall that $r=2$)
\begin{equation}\label{nu}
\nu ~=~ \left\lceil \log_2\left(1+\frac{h}{h_{11}^0}\right)\right\rceil,
\end{equation}
and, finally, $h_{11}$ is ``adjusted'' so that $t_{1\nu}=h$:
\begin{equation}\label{h11}
h_{11} ~=~ \frac{h}{2^\nu-1}.
\end{equation}
Clearly, $h_{11}\le h_{11}^0$, and $h_{11}=h_{11}^0$ only in the case where the argument of $\lceil\cdot\rceil$ at the r.h.s. in \eqref{nu} is an integer.

\subsection{The case of a regular vector field}\label{regf}
It may happen that the vector field evaluated along the solution is everywhere smooth, including the initial point. In such a case, the initial graded mesh would be useless, and using a straight uniform mesh would be more efficient. In order to decide whether this can be done, an initial integration step with the timestep $h$ in \eqref{h} is performed. 
The approximate problem is then given (let us neglect, for the sake of brevity, the quadrature error) by\,\footnote{Since on the first subinterval $[0,h]$ the argument of $\sigma$ and $\sigma_1$, as well as that of $y$ and $y_1$ is formally the same, we shall omit the subscript 1, for the sake of brevity.}
$$%\begin{equation}\label{sigh}
\sigma\espo\aa(ch) ~=~ \sum_{j=0}^{s-1} P_j(c)\gamma_j(\sigma) ~\equiv~ f(\sigma(ch)) - R_s(c), \qquad c\in[0,1],
$$%\end{equation}
with
\begin{equation}\label{Rs}
R_s(c) ~=~ \sum_{j\ge s} P_j(c)\gamma_j(\sigma),
\end{equation}
in place of
$$%\begin{equation}\label{yh}
y\espo\aa(ch) ~=~ f(y(ch)), \qquad c\in[0,1].
$$%\end{equation}
Consequently,
$$%\begin{equation}\label{errh}
y(ch)-\sigma(ch) ~=~ \frac{h^\aa}{\Gamma(\aa)}\int_0^c (c-\tau)^{\aa-1}\left[ f(y(\tau h))-f(\sigma(\tau h)) + R_s(\tau)\right]\dd\tau, \qquad c\in[0,1].
$$%\end{equation}
Then, assuming $f$ Lipschitz continuous with (local) constant $L$, from the fractional Gronwall Lemma \cite[Theorem\,2.2]{webb} one derives
\begin{equation}\label{erro}
\|y-\sigma\| ~\le~ \frac{h^\aa E_\aa(L h^\aa)}{\Gamma(\aa+1)}\|R_s\|,
\end{equation}
with $\|\cdot\|$ the uniform norm and $E_\aa(z)$ the one-parameter Mittag-Leffler function. 
The following result holds true.

\begin{theo}\label{gamjh}
Assume $f\circ\sigma\in C^s[0,h]$, ~then~ $\gamma_j(\sigma) = O(h^{\min\{j,s\}})$, ~$j=0,1,\dots$.
\end{theo}
\proof
Let us denote $$z(ch)~=~f(\sigma(ch)) ~=~ \sum_{i=0}^{s-1}\frac{z\espo i(0)}{i!} (ch)^i + g(ch)h^s, \qquad c\in[0,1],$$
because of the regularity hypothesis, having set the remainder
$$g(ch) ~=~ \frac{1}{(s-1)!}\int_0^c(c-\tau)^{s-1}z\espo s(\tau h)\dd\tau.$$
Consequently (see \eqref{Pj} and \eqref{gamj}), for all ~$j=0,1,\dots$:
\begin{eqnarray*}
\gamma_j(\sigma)&=& \int_0^1\omega(c) P_j(c)z(ch)\dd c\\
 &=&\sum_{i=0}^{s-1} \frac{z\espo i(0)}{i!} h^i \int_0^1 \omega(c) P_j(c)c^i\dd c ~+~h^s\int_0^1\omega(c)P_j(c) g(ch)\dd c\\
 &=&\sum_{i=j}^{s-1} \frac{z\espo i(0)}{i!} h^i \int_0^1 \omega(c) P_j(c)c^i\dd c ~+~O(h^s) ~=~ O(h^{\min\{j,s\}}).\,\QED
\end{eqnarray*}
Theorem~\ref{gamjh}, in turn, implies the following straightforward result.
\begin{cor}\label{Rserr}
Assume $f\circ\sigma\in C^s[0,h]$, then, with reference to \eqref{Rs}, ~$\|R_s\| = O(h^s).$
\end{cor}
Consequently, from \eqref{erro} one obtains that, assuming that the vector field is suitably smooth at the initial point, then the error
is $O(h^{s+\aa})$, which is sharper than the global bound \eqref{E}. 

Motivated by \eqref{erro} and the expected decay of the Fourier-Jacobi coefficients for sufficiently regular vector fields, we adopt the following inexpensive estimates, based on the last two retained coefficients:
\begin{eqnarray}\label{errf}
\|R_s\| &\approx& \max\{ \|\hgam_{s-2}\|, \|\hgam_{s-1}\|\},\\[3mm] \label{erry}
\|y-\sigma\| &\approx & \frac{h^\aa}{\Gamma(\aa+1)} \max\{ \|\hgam_{s-2}\|, \|\hgam_{s-1}\|\}.
\end{eqnarray}
In the last estimate, for the sake of computational simplicity we have neglected the term $E_\aa(Lh^\aa)$ in \eqref{erro}. The solution is then accepted if
\begin{equation}\label{testh}
\frac{h^\aa}{\Gamma(\aa+1)} \max\{ \|\hgam_{s-2}\|, \|\hgam_{s-1}\|\} ~\le~ \tol
\end{equation}
with $\tol$ a suitably small tolerance. 

\begin{rem}\label{quaderr}
In the estimate \eqref{testh} we have used 
$$\hgam_j = \sum_{i=1}^k b_i P_j(c_i) f(\sigma(c_ih)), \qquad j=s-2,s-1,$$
in place of $\gamma_{s-2}(\sigma), \gamma_{s-1}(\sigma)$, respectively, since the quadrature error is at least $O(h^s)$, in the hypothesis of Theorem~\ref{gamjh}.
\end{rem}

\subsection{Spectral accuracy}\label{spectral}

It is worth mentioning that the estimate \eqref{testh} could be used as an estimate of the local error for a general variable mesh \eqref{mesh},
\begin{equation}\label{taun}
\tau_n ~:=~\frac{h_n^\aa \|R_s^n\|}{\Gamma(\aa+1)}~\approx~ \frac{h_n^\aa}{\Gamma(\aa+1)}\max\{ \|\hgam_{s-2}^n\|, \|\hgam_{s-1}^n\|\},
\end{equation}
with $R_s^n(c)$ defined according to \eqref{Rs} by formally replacing $\sigma$ with $\sigma_n$, 
in order to implement a variable stepsize strategy, even though this implementation is not considered here.

Further, \eqref{taun}  continues to be valid even in the case where the timestep used is not small, as is the case when the vector field  is very smooth (ideally, locally analytic).  As a matter of fact, FHBVM$(k,s)$ methods are usually implemented by choosing $k\ge s\gg1$, thus used as {\em spectrally accurate methods in time}. Consequently, in such a case, accuracy can be gained either by reducing the timestep, or by increasing $s$. This means that in general one cannot assume that the timestep is {\em small}, and we must discuss convergence in a spectral sense, as done for HBVMs in \cite{ABI2020}.  For this purpose, the following preliminary results hold true.

\begin{lem}\label{pj}
With reference to \eqref{Pj},  one has: $$\int_0^1 \omega(c) |P_j(c)|\dd c ~\le~ 1,\qquad j=0,1,\dots.$$
\end{lem}
\proof In fact, since $\omega(c)\ge0$,
$$\omega(c)|P_j(c)| ~=~ \sqrt{\omega(c)}|P_j(c)|\sqrt{\omega(c)}, \qquad c\in[0,1].$$ Then, from Cauchy-Schwarz one has:
$$
\int_0^1\omega(c) |P_j(c)|\dd c ~\le~ \left( \int_0^1 \omega(c)P_j(c)^2\dd c\right)^{\frac{1}2}\left( \int_0^1 \omega(c)\dd c\right)^{\frac{1}2}= 1.\,\QED
$$

\medskip
\begin{lem}\label{Qj}
With reference to \eqref{Pj},  denoting, for $\rho>1$, $\C_0(\rho)$ the circle centered at 0 and radius $\rho$ of the complex plane, and setting
\begin{equation}\label{Qj}
Q_j(\xi) ~=~ \int_0^1\omega(c)\frac{P_j(c)}{\xi-c}\dd c, \qquad \xi\in\C_0(\rho),
\end{equation}
one has: 
\begin{equation}\label{norma}
\|Q_j\|_\rho ~:=~ \max_{\xi\in\C_0(\rho)}|Q_j(\xi)| ~\le~ \frac{\rho^{-j}}{\rho-1}, \qquad j=0,1,\dots.
\end{equation}
\end{lem}
\proof 
In fact, considering that, for $\xi\in\C_0(\rho)$,\,  $|\xi|=\rho>1$, and taking into account \eqref{Pj}, one has:
\begin{eqnarray*}
Q_j(\xi) &=& \xi^{-1}\int_0^1 \omega(c)\frac{P_j(c)}{1-\xi^{-1}c}\dd c ~=~ \xi^{-1}\int_0^1 \omega(c)P_j(c)\sum_{\ell\ge0}(\xi^{-1}c)^\ell \dd c\\
&=&\xi^{-1}\sum_{\ell\ge j} \xi^{-\ell}\int_0^1\omega(c)P_j(c) c^\ell\dd c~=~ \xi^{-j-1}\sum_{\ell\ge0} \xi^{-\ell}\int_0^1 \omega(c) P_j(c)c^{j+\ell}\dd c.
\end{eqnarray*}
Next,  passing to norms and by taking into account of Lemma~\ref{pj}, one obtains:
\begin{eqnarray*}
\|Q_j\|_\rho &\le & \rho^{-j-1}\sum_{\ell\ge0}\rho^{-\ell} ~=~\frac{\rho^{-j}}{\rho-1}.\,\QED
\end{eqnarray*}

As a consequence, we can now state the following result.\footnote{For the sake of brevity, we omit the subscript $n$ for $\sigma$.}

\begin{theo}\label{gamjrho}
Assume that $z=f\circ\sigma$ is analytic in $\B_0(r^*)$, the closed ball of radius $r^*$ of the complex plane centered at 0. Then, for all $h\in(0,h^*]$, $h^*<r^*$, there exists a constant $K$, independent of $h$, such that:
\begin{equation}\label{rho}
\|\gamma_j(\sigma)\|~\le~ K \rho^{-j}, \qquad\mbox{with}\qquad  \rho ~=~ \frac{r^*}h ~\ge~ \frac{r*}{h^*} ~=:~\rho^* ~>~1.
\end{equation}
\end{theo}
\proof In fact, in the above hypothesis, for all $h\le h^*$, the function ~$z_h(c) := z(ch) = f(\sigma(ch))$~ is analytic in $\B_0(\rho)$, with $\rho$ defined according to \eqref{rho}. Consequently, by taking into account \eqref{Qj} and the Cauchy integral formula, one has:
\begin{eqnarray*}
\gamma_j(\sigma)&=&\int_0^1\omega(c)P_j(c)f(\sigma(ch))\dd c ~=~\int_0^1\omega(c)P_j(c)z_h(c)\dd c\\
&=&\int_0^1 \omega(c) P_j(c) \left[\frac{1}{2\pi \ii}\int_{\C_0(\rho)}\frac{z_h(\xi)}{\xi-c}\dd\xi\right]\dd c
~=~\frac{1}{2\pi\ii}\int_{\C_0(\rho)} z_h(\xi)Q_j(\xi)\dd\xi.
\end{eqnarray*}
Consequently, from \eqref{norma} and \eqref{rho}, one has:
$$\|\gamma_j(\sigma)\|~\le~ \rho \|z_h\|_\rho\,\|Q_j\|_\rho ~\le~  \|z_h\|_\rho\frac{\rho}{\rho-1} \, \rho^{-j} ~\le~  \|z_h\|_\rho\frac{\rho^*}{\rho^*-1} \, \rho^{-j}.$$
considering that
$$\|z_h\|_\rho ~=~ \max_{|\xi|=\rho} |z_h(\xi)| ~=~ \max_{|\xi|h=r^*}|z(\xi h)| ~=~ \|z\|_{r^*},$$
the statement then follows by setting 
$$K= \frac{\rho^*}{\rho^*-1} \|z\|_{r^*}.\,\QED$$

\medskip
From the result of Theorem~\ref{gamjrho}, it then follows that (see \eqref{Rs})
$$\|R_s\| = O(\rho^{-s}).$$
Moreover, the exponential decay of the coefficients provides a further motivation for using the heuristics \eqref{errf}-\eqref{erry} also when relatively large timesteps are considered. This, in turn, allows using \eqref{taun} as an estimate of the local error at the time step $n$, in a possible variable stepsize implementation of the methods.
In this paper, however, we are confined to the efficient implementation of the mixed-mesh strategy described by \eqref{h}--\eqref{grad1}, with the possible use of a uniform mesh only, in the case where the vector field, evaluated along the solution, is smooth also at the initial point. In more detail, the Matlab\cpr\, code \fhbvm\, here presented, will use a pure uniform mesh if, by setting
$$\hat y_1 ~=~ T_\ell(h)+\frac{h^\aa}{\Gamma(\aa+1)}\hgam_0$$
the approximation at $t_1=h$, one has that the nonlinear iteration for solving \eqref{gamj1}, with $n=1$, converges and (see \eqref{errf}--\eqref{testh}), for a suitably small tolerance $\tol$:\footnote{In the current release of the code, $\tol=10^3 u$, being $u$ the machine epsilon.}
$$\frac{h^\aa}{\Gamma(\aa+1)}\max\{\|\hgam_{s-2}\|_\infty,\|\hgam_{s-1}\|_\infty\} ~\le~ \tol \cdot \max\{1,\|\hat y_1\|_\infty\}.$$

\subsection{Optimizing the evaluation of the memory term}\label{mterm}
In case of the mixed mesh \eqref{h}--\eqref{grad1}, the evaluation of the memory term in the uniform part of the mesh can be optimized as follows. In fact, setting 
$$\hgam_j^{1i}, \qquad j=0,\dots,s-1, \qquad i = 1,\dots,\nu,$$
the approximate Fourier coefficients of $\sigma(t)$ restricted to the subinterval $[t_{1,i-1},t_{1i}]$, $i=1,\dots,\nu$, of the graded mesh (see \eqref{grad}), and
$$\hgam_j^n, \qquad j=0,\dots,s-1, \qquad n=2,\dots,N,$$
those on the subinterval $[t_{n-1},t_n]$, $n=2,\dots,N$, in the uniform part (see \eqref{h}), the memory term on this latter part of the mesh can be rewritten (see \eqref{GJ}, \eqref{sigi}-\eqref{mem}, \eqref{Innuj_h}, and recall that $h_n=h$, for $n\ge 2$) as:
\begin{eqnarray}\nonumber
\phi_n(c_i) &=& T_\ell^n(c_ih) ~+~ \sum_{\rho=1}^\nu h_{1\rho}^\aa\sum_{j=0}^{s-1} I_{n,\rho,j}^\aa(c_i)\hgam_j^{1\rho}~+~h^\aa\sum_{\rho=2}^{n-1}\sum_{j=0}^{s-1}J_j^\aa(n-\rho+c_i)\hgam_j^\rho,\\[2mm] && \qquad \qquad i=1,\dots,k,\qquad n=2,\dots,N. \label{mem_ni}
\end{eqnarray}
In particular, considering that $\xi:=n-\rho\in\{1,\dots,N-2\}$, the integrals $J_j^\aa(\xi+c_i)$, $\xi=1,\dots,N-2,$ can be computed in advance once for all, as well as $T_\ell^n(c_ih)$, $i=1,\dots,k$. Consequently, the first and the last term at the r.h.s. in \eqref{mem_ni} are not an issue. We consider, therefore, only the second term, and try to optimize the evaluation of (see \eqref{Innuj}, \eqref{Innuj1}, and \eqref{Jj}):
$$\sum_{\rho=1}^\nu h_{1\rho}^\aa\sum_{j=0}^{s-1} I_{n,\rho,j}^\aa(c_i)\hgam_j^{1\rho} ~=~ \sum_{\rho=1}^\nu \frac{h_{1\rho}^\aa}{\Gamma(\aa)}\sum_{j=0}^{s-1} \hgam_j^{1\rho}\int_0^1(x_{n\rho}^i-\tau)^{\aa-1}P_j(\tau)\dd\tau,$$
having set
\begin{equation}\label{xnroi}
x_{n\rho}^i ~:=~ \frac{t_{n-1}-t_{1,\rho-1}+c_ih}{h_{1\rho}} ~=~ \frac{(n-1+c_i)h-t_{1,\rho-1}}{h_{1\rho}},
\end{equation}
so that ~$I_{n,\rho,j}^\aa(c_i)\equiv J_j^\aa(x_{n\rho}^i).$~ The following result holds true.
\begin{theo}\label{xprop}
With reference to \eqref{xnroi}, one has: $$x_{n\rho}^i~\ge~2, \qquad i=1,\dots,k, \qquad \rho=1,\dots,\nu, \qquad n\ge 3.$$
\end{theo}
\proof In fact,  recalling that $t_{1\nu}=h$, so that $t_{1,\nu-1}=h-h_{1\nu}$, and taking into account that (see \eqref{grad}-\eqref{grad1} with $r=2$) $$h_{1\nu}~=~h_{11}2^{\nu-1}, \qquad h_{11}(2^\nu-1)~=~h,$$
one has, for all ~$i=1,\dots,k$, ~$\rho=1,\dots,\nu$, ~and~ $n\ge 3$:
\begin{eqnarray*}
x_{n\rho}^i &\ge&\frac{(n-1+c_i)h-t_{1,\nu-1}}{h_{1\nu}} ~=~\frac{(n-1+c_i)h-(h-h_{1\nu})}{h_{1\nu}}\\[2mm]
&=& 1 + \frac{(n-2+c_i)h}{h_{1\nu}} ~\ge~ 1+\frac{h}{h_{1\nu}}~=~1+\frac{2^\nu-1}{2^{\nu-1}}~\ge~2,
\end{eqnarray*}
whichever is the value $\nu\ge1$ considered.\,\QED\bigskip

Consequently, for $n\ge 3$, considering that the integrals $J_j^\aa(x_{n\rho}^i)$ have a (very) regular integrand, we can use a high-order Gauss-Legendre formula for approximating  them up to roundoff (in the code \fhbvm, for this purpose we use  a Gauss-Legendre formula of order $2\kappa=60$, with nodes and weights $(\xi_\iota,\beta_\iota)$, $\iota=1,\dots,\kappa$, whenever $x_{n\rho}^i\ge1.1$): this, in turn, allows for an optimization of the computation of this term. In fact,
\begin{eqnarray*}\lefteqn{
\sum_{\rho=1}^\nu \frac{h_{1\rho}^\aa}{\Gamma(\aa)}\sum_{j=0}^{s-1} \hgam_j^{1\rho}\int_0^1(x_{n\rho}^i-\tau)^{\aa-1}P_j(\tau)\dd\tau ~\approx~
\sum_{\rho=1}^\nu \frac{h_{1\rho}^\aa}{\Gamma(\aa)}\sum_{j=0}^{s-1} \hgam_j^{1\rho}\sum_{\iota=1}^\kappa
\beta_\iota (x_{n\rho}^i-\xi_\iota)^{\aa-1}P_j(\xi_\iota)}\\[2mm]
&=&\sum_{\rho=1}^\nu\sum_{\iota=1}^\kappa \left(\beta_\iota \frac{h_{1\rho}^\aa}{\Gamma(\aa)}\sum_{j=0}^{s-1}
P_j(\xi_\iota) \hgam_j^{1\rho}\right)(x_{n\rho}^i-\xi_\iota)^{\aa-1}~\equiv~ \sum_{\rho=1}^\nu\sum_{\iota=1}^\kappa q_{\rho\iota}^\aa (x_{n\rho}^i-\xi_\iota)^{\aa-1},
\end{eqnarray*}
having set the vectors
\begin{equation}\label{qroi}
q_{\rho\iota}^\aa ~:=~ \beta_\iota \frac{h_{1\rho}^\aa}{\Gamma(\aa)}\sum_{j=0}^{s-1} P_j(\xi_\iota)\hgam_j^{1\rho}, \qquad \rho = 1,\dots,\nu, \qquad \iota=1,\dots,\kappa.
\end{equation}
Since the $\nu\kappa$ vectors in \eqref{qroi} are independent of both $n$ and $i$ in \eqref{mem_ni}, they can be computed once for all, as soon as we start  approximating the given problem on the uniform part of mesh. As is clear, a gain factor of $s$ in the evaluation of this part of the memory term is to be expected and, consequently, this approach turns out to be very effective in the case where $N$ in \eqref{h} is large.

\section{Numerical tests}\label{numtest}

In this section we report a few numerical tests using the code \fhbvm, which implements a FHBVM(22,22) method with the {\em automatic} mixed-mesh strategy described in Sections~\ref{appros} and \ref{regf}, and with the optimization for evaluating the memory term described in Section~\ref{mterm}. Its calling sequence is:

\medskip
\centerline{\tt [t,y,etim] = fhbvm\_auto( fun, y0, T, N[, linear] )}
\medskip

\no In input:
\begin{itemize}
\item {\tt fun} is a string or a function handle of a function such that:
\begin{itemize}
\item {\tt fun()} returns $\alpha$;
\item {\tt fun(t,y)} returns $f(t,y)$, also in vector mode, in row-wise form;
\item {\tt fun(t,y,1)} returns the Jacobian of $f$ evaluated at $(t,y)$. In the case where the Jacobian is diagonal, it can be returned as a vector. In general, also sparse matrices are handled; 
\end{itemize}
\item {\tt y0} is an $\ell\times m$ matrix with the initial conditions in \eqref{ivp}, in row-wise form;
\item {\tt T} is the final integration time;
\item {\tt N} is an integer such that $h={\tt T/N}$ is the constant timestep in \eqref{h};
\item {\tt linear} is an optional flag, to be specified when the problem is linear with a constant Jacobian matrix. In such a case, the Jacobian matrix is evaluated only once, and the solution procedure is optimized accordingly.
\end{itemize}
\no In output:
\begin{itemize}
\item {\tt (t,y)} contain the computed mesh and solution. In this case, the vector {\tt t} also contains the possible initial graded mesh \eqref{grad}-\eqref{grad1};
\item {\tt etim} contains the total execution time.
\end{itemize}
\medskip

 The code \fhbvm\, is compared with the previous versions of the codes based on FHBVMs, {\tt fhbvm} \cite{BGI2024,BGI2025} and {\tt fhbvm2} \cite{BGIV2026}. All the test problems are taken from the FDE-Testset \cite{FDETestset}, and all comparisons are performed by using the parameters specified there for each code and problem: as a matter of fact, the FDE-Testset has been released to provide a fair comparison of Matlab\cpr\, codes by using a clearly stated procedure.
 
 As usual, for each problem the codes are compared by means of {\em Work-Precision Diagrams (WPDs)}, where the accuracy is plotted against the execution time (in sec). The accuracy is measured in terms of {\em mixed-error significant computed digits (mescd)} \cite[Section\,4]{FDETestset}:
 $${\rm mescd} = \max\left\{0,\,-\log_{10}\max_n\left\| (y(t_n)-y_n)./(1+|y(t_n)|)\right\|_\infty \right\},$$
 with (see \eqref{mesh}) ~$y(t_n)$ and $y_n$ respectively the reference and the approximate solution, $|y(t_n)|$ the vector of the absolute values, and $./$ the component-wise division between vectors.\footnote{Roughly speaking, the {\em mescd} is the number of correct significant digits in the numerical solution.} 
 
 In particular, we report results concerning  Problems 3--10 in the FDE-Testset, and we refer to \cite{FDETestset} for a full description of the problems: in the sequel, we merely report their equations. We also compare the new code with the Matlab\cpr codes {\tt fde12} (in the PECE implementation) and {\tt flmm2} (using the fractional trapezoidal rule) \cite{Garr11}: for all problems, the parameters used for each code are those specified in \cite{FDETestset}, so that we shall only report the parameters {\tt N} used for the code \fhbvm. For this latter code, the parameter {\tt linear} is set, when the problem is linear.
 
 All numerical tests have been done  on a 12-core M4-pro silicon-based computer with 64 GB of shared memory, using Matlab\cpr\, R2025a. The obtained results are reported below.
 
 \subsubsection*{Problem~3 from \cite{FDETestset}}
\begin{figure}
\centering
 \includegraphics[width=14cm]{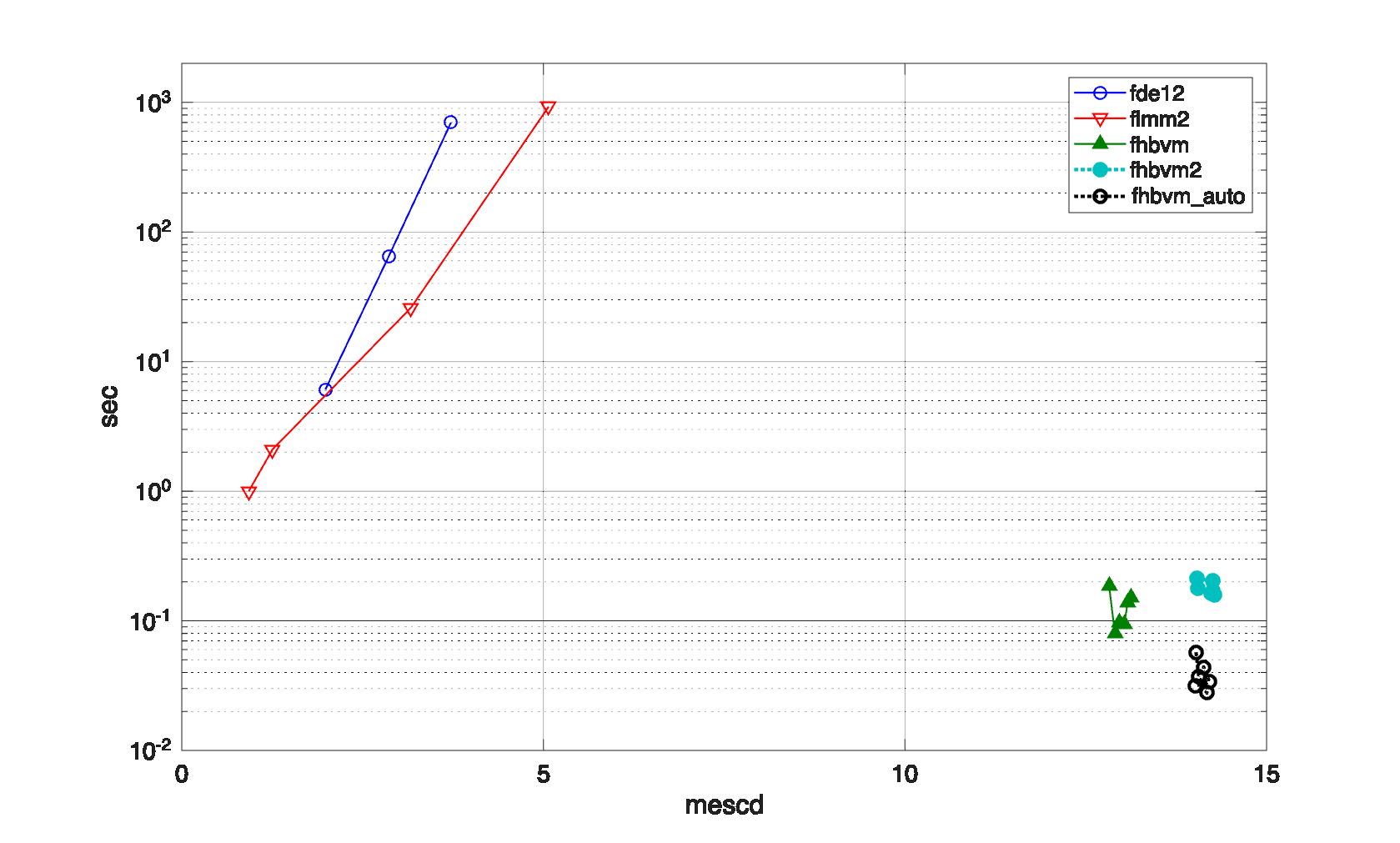}
 \caption{WPD for Problem \eqref{prob3}.}
 \label{fig3}
 \end{figure}

 This is a linear problem:
 \begin{equation}\label{prob3}
 y\espo {0.5} = \frac{1}5\pmatrix{rr} -92 &-87\\ -58 &-63 \endpmatrix y -\frac{1}{10}\pmatrix{c} 67\\ 83\endpmatrix, \qquad t\in[0,10^2], \qquad y(0)=\pmatrix{r}5\\ 10\endpmatrix.
 \end{equation}
 For the code \fhbvm~ we use the same parameters {\tt N} used in \cite{FDETestset} for {\tt fhbvm2}:  ${\tt N} =10i$, $i=5,\dots,10$. The obtained results are depicted in Figure~\ref{fig3}: from them, one clearly obtains that the codes based on high-order FHBVMs are the most efficient and, among them, the new code is the best one, since it achieves  approximately 14 mescd, with a substantial reduction in execution time, compared with both previous FHBVM implementations.
 
 \subsubsection*{Problem~4 from \cite{FDETestset}}
\begin{figure}
\centering
 \includegraphics[width=14cm]{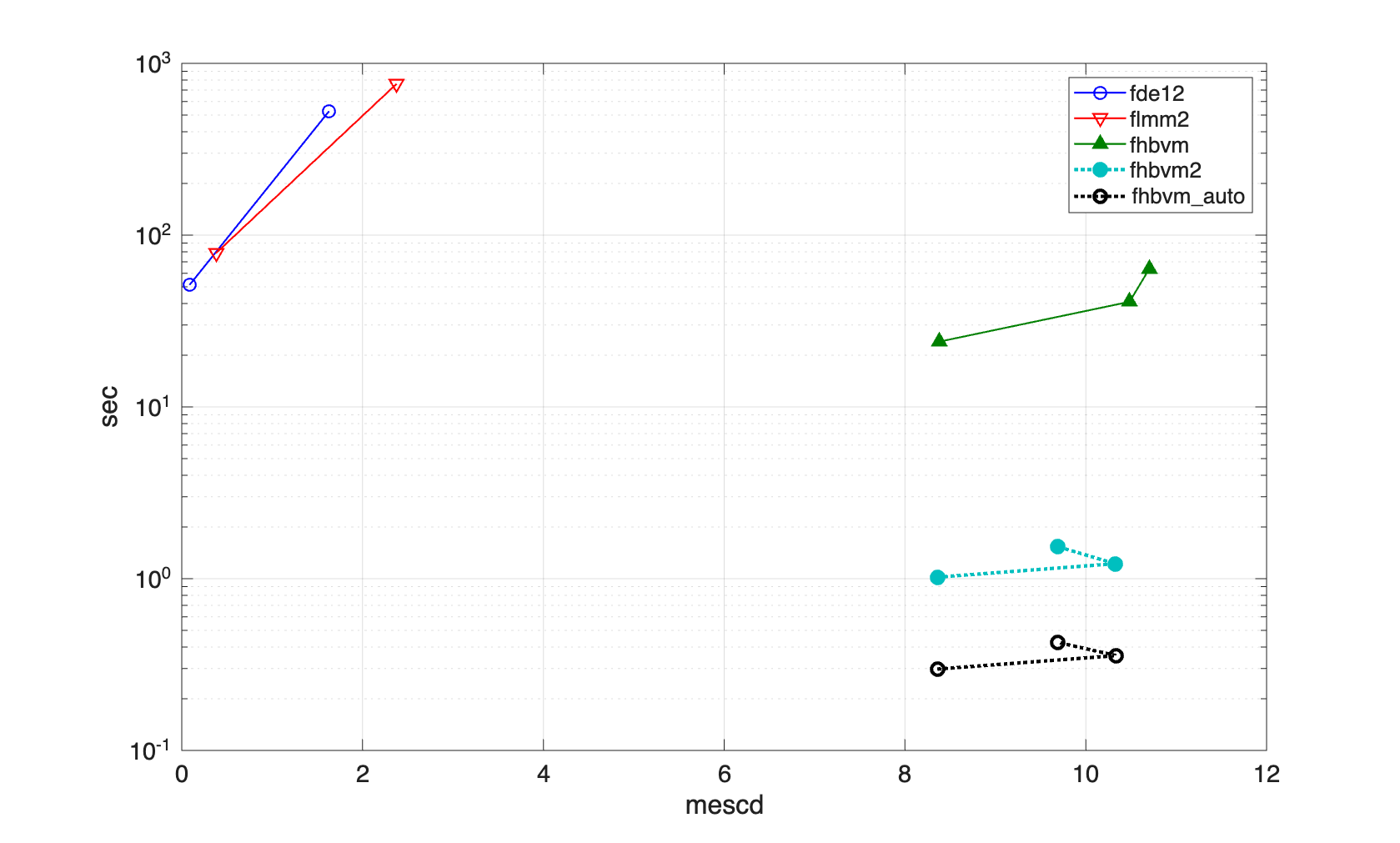}
  \caption{WPD for Problem \eqref{prob4}.}
 \label{fig4}
 \end{figure}

 This problem is also linear:
 \begin{equation}\label{prob4}
 y\espo {0.5} = \frac{1}8\pmatrix{rrrrr} 
41 &41 &-38 &40 &~-2\\
-79 & 81 & 2 & 0 &-2\\
20 &-60 & 20 & -20 & -8\\
-22 & 58 & -24 & 20 & -4\\
1 & 1 & -2 & -4 & -2
\endpmatrix y, \qquad t\in[0,20], \qquad
y(0) = \pmatrix{r} 1\\ 2\\ 3\\ 4\\ 5\endpmatrix.
 \end{equation}
 Its solution is of oscillatory type, and turns out to be very difficult to solve.  For the code \fhbvm~ we use the same parameters {\tt N} used in \cite{FDETestset} for {\tt fhbvm2}:  ${\tt N} =300, 400, 500$. The obtained results are depicted in Figure~\ref{fig4}: also in this case, the codes based on high-order FHBVMs are more efficient and, among them, the new code is the most effective. As a matter of fact, the new implementation achieves essentially the same accuracy as {\tt fhbvm2}, while further reducing the execution time by a factor of approximately three to four.

 \subsubsection*{Problem~5 from \cite{FDETestset}}
\begin{figure}
\centering
 \includegraphics[width=14cm]{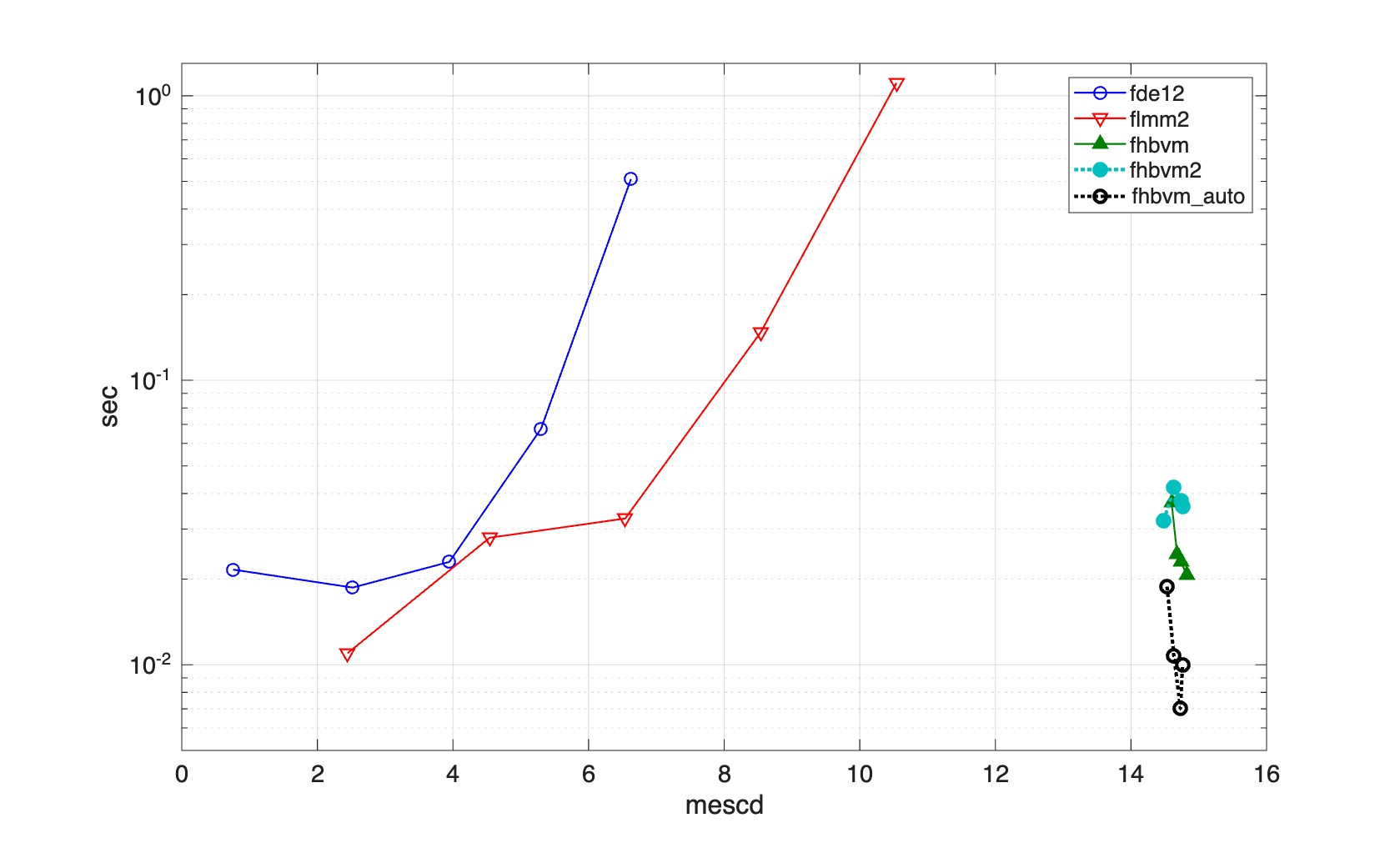}
  \caption{WPD for Problem \eqref{prob5}.}
 \label{fig5}
 \end{figure}

 This problem is nonlinear:
 \begin{eqnarray}\nonumber
 y\espo\aa &=& -y^{3/2} +\frac{\Gamma(9)}{\Gamma(9-\aa)}t^{8-\aa}-3\frac{\Gamma(5+\aa/2)}{\Gamma(5-\aa/2)}t^{4-\aa/2}+\left(\frac{3}2t^{\aa/2}-t^4\right)^3+\frac{9}4\Gamma(\aa+1),\\[2mm]
 y(0)&=&0, \qquad t\in[0,1],  \qquad\qquad\aa\in(0,1),\label{prob5}
 \end{eqnarray}
and we consider the value $\aa=0.3$. For \fhbvm\, we consider the same values ${\tt N} = 5,10,15,20,$ used for {\tt fhbvm2}.  
Although the solution has a weak initial singularity, the vector field evaluated along the exact solution is considerably smoother. In this case, \fhbvm\, correctly detects that a graded mesh is unnecessary to attain the desired accuracy, and correctly selects the use of a uniform meh, for all values of $N$ except the first one. The obtained results are depicted in Figure~\ref{fig5}: from them, one clearly obtains that the codes based on high-order FHBVMs, and in particular the new one, are the most efficient.
 
 \subsubsection*{Problem~6 from \cite{FDETestset}}
\begin{figure}
\centering
 \includegraphics[width=14cm]{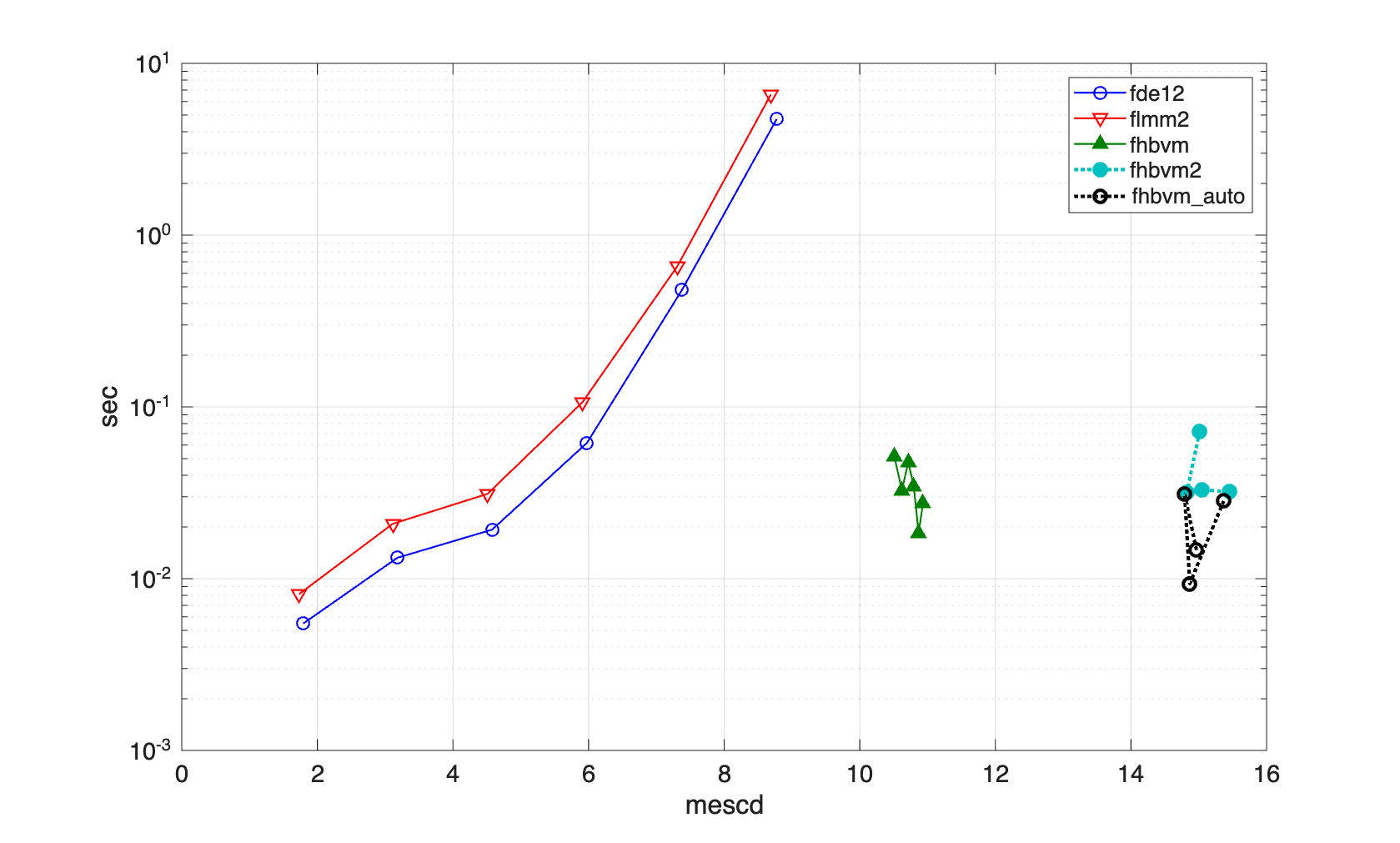}
 \caption{WPD for Problem \eqref{prob6}.}
 \label{fig6}
 \end{figure}

 The problem is:
 \begin{equation}\label{prob6}
 y\espo{1.5} = \frac{y^2-(t^{1.9}-1)^2}2 + \frac{\Gamma(2.9)}{\Gamma(1.4)}t^{0.4}, \qquad t\in[0,1], \qquad y(0)=-1,\quad y'(0)=0.
 \end{equation}
 For the code \fhbvm\, we use the same parameters ${\tt N} = 5,10,15,20$ used for {\tt fhbvm2}. The obtained results are depicted in Figure~\ref{fig6}: as before, the codes based on high-order FHBVMs are more efficient and, among them, {\tt fhbvm2} and \fhbvm\, are the most effective. It is worth mentioning that in this example both the solution, and the vector field evaluated along it, exhibit reduced regularity at the initial point. The automatic mixed-mesh strategy implemented in \fhbvm\, successfully copes with this difficulty, yielding an accuracy comparable with that of {\tt fhbvm2}, though without requiring the user to specify the parameters of the initial graded mesh.
 
 \subsubsection*{Problem~7 from \cite{FDETestset}}
\begin{figure}
\centering
 \includegraphics[width=14cm]{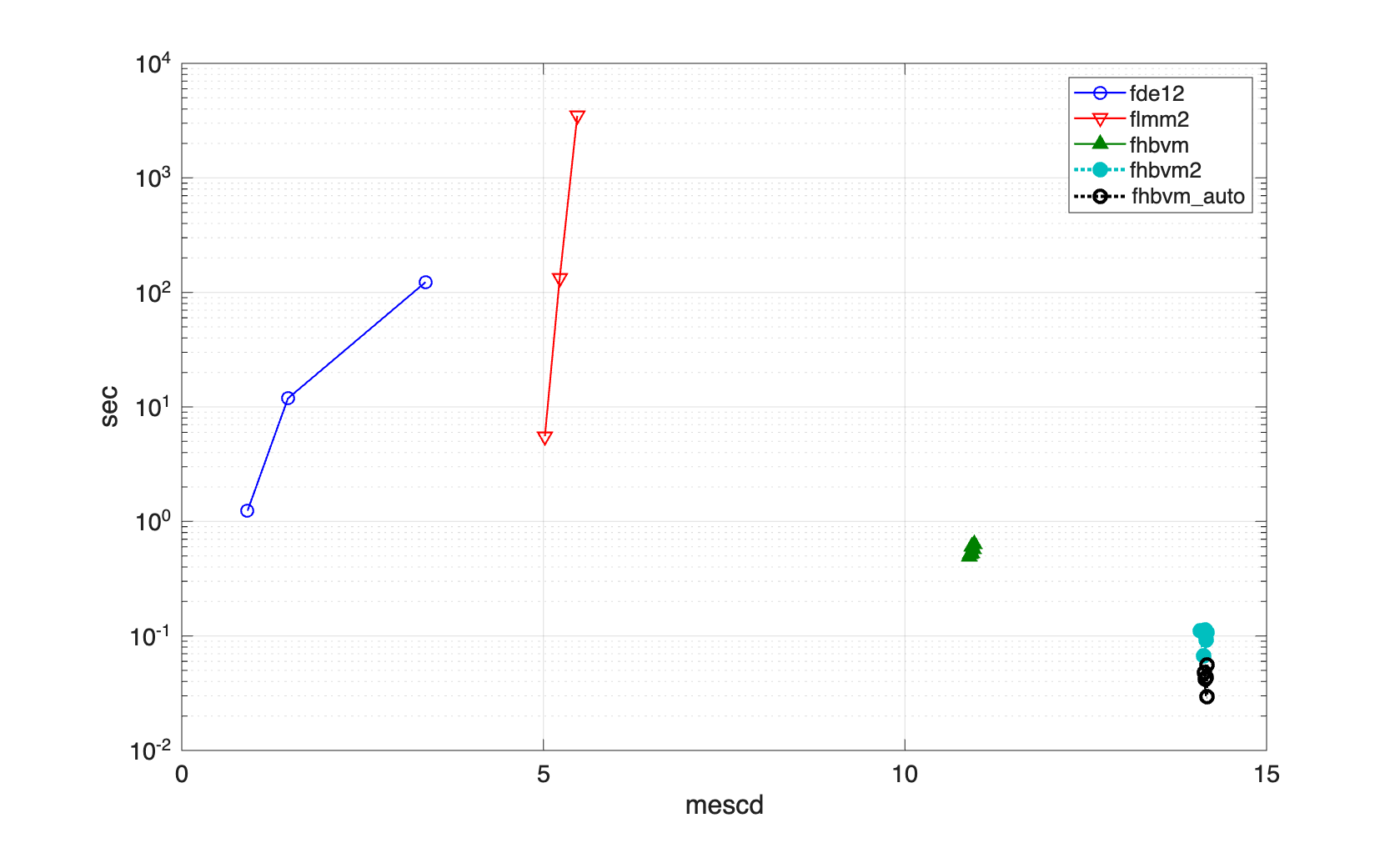}
  \caption{WPD for Problem \eqref{prob7}.}
 \label{fig7}
 \end{figure}

 This problem is nonlinear:
 \begin{eqnarray}\nonumber
 y\espo{0.2} &=&\left((1-t^2)^2+(4+2t^{0.1}-3t^{0.3})t^{0.2}\right)^2-y^2+\frac{24}{\Gamma(4.8)}t^{3.8}-\frac{4}{\Gamma(2.8)}t^{1.8}\\ &&-3\frac{\Gamma(1.5)}{\Gamma(1.3)}t^{0.3} +2\frac{\Gamma(1.3)}{\Gamma(1.1)}t^{0.1}+4\Gamma(1.2),
 \qquad t\in[0,2], \qquad y(0)=1. \label{prob7} 
 \end{eqnarray}
 Its numerical solution may be quite difficult, in general. For \fhbvm\, we use the same values ${\tt N} = 10,15,20,25,30$, used for the code {\tt fhbvm2}. The obtained results are depicted in Figure~\ref{fig7}: again, the codes based on high-order FHBVMs are more efficient and, among them, {\tt fhbvm2} and \fhbvm\, are the most effective. 
 
 \subsubsection*{Problem~8 from \cite{FDETestset}}
\begin{figure}
\centering
 \includegraphics[width=14cm]{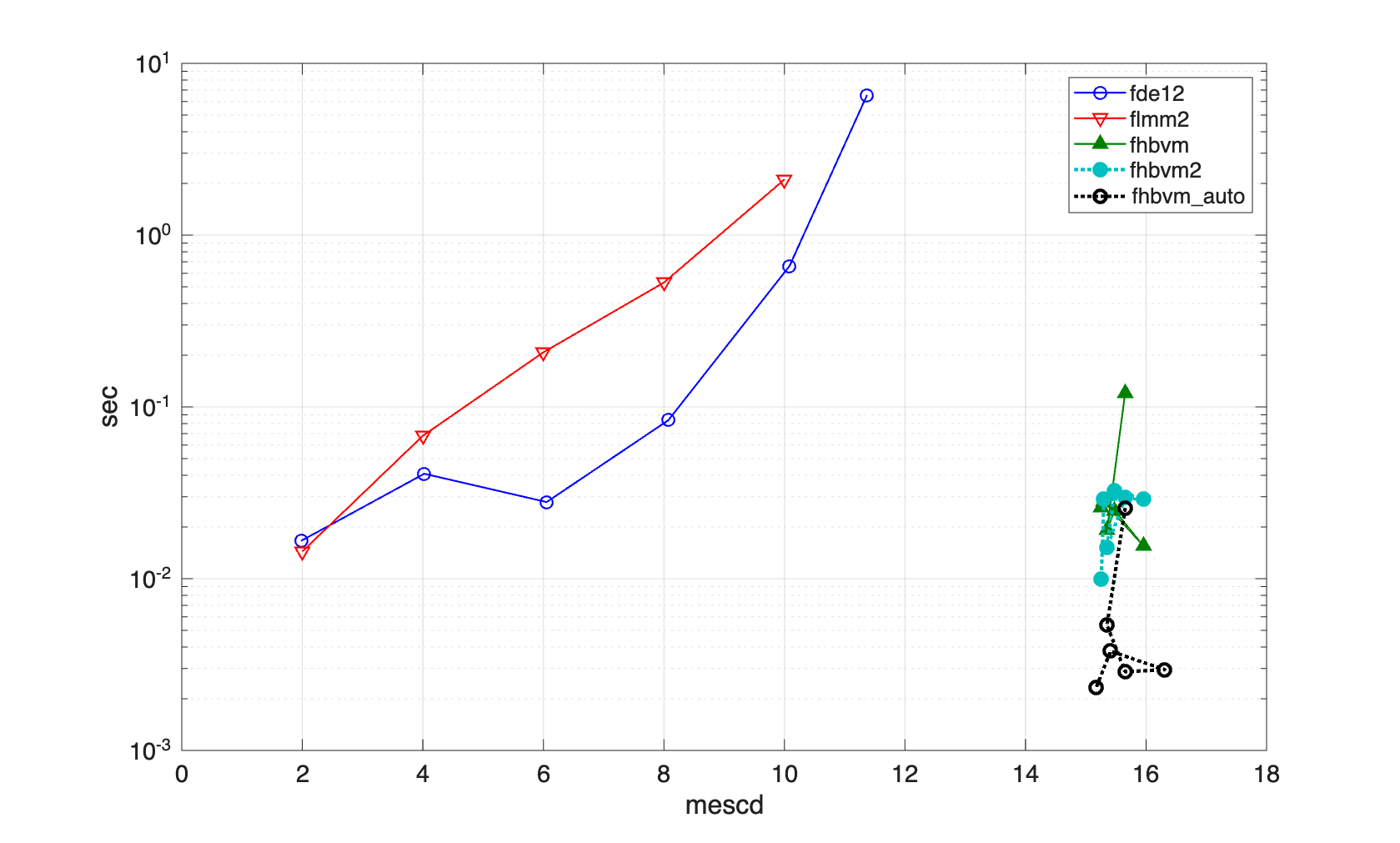}
  \caption{WPD for Problem \eqref{prob8}.}
 \label{fig8}
 \end{figure}

 This is a nonlinear system:
 \begin{eqnarray}\nonumber
 y_1\espo\aa &=& \frac{\Gamma(4+\aa)}6 t^3-t^{8+2\aa}+y_2^2,\qquad y_2\espo\aa~=~\frac{\Gamma(5+\aa)}{24}t^4+t^{3+\aa}-y_1,\qquad t\in[0,2],\\[2mm]
&&y_1(0)=y_1'(0)=y_2(0)=y_2'(0)=0, \qquad\qquad \aa\in(1,2),
 \label{prob8}
 \end{eqnarray}
 and we consider $\aa=1.25$. 
 Its solution is smooth at the origin, as well as the vector field. The code \fhbvm\, correctly detects the use of a uniform mesh, for all the considered values of ${\tt N} = 5,6,7,8,9,10$. The obtained results are depicted in Figure~\ref{fig8}: from them, one clearly obtains that the codes based on high-order FHBVMs are more efficient, the new code being the most effective.
 
 \subsubsection*{Problem~9 from \cite{FDETestset}}
\begin{figure}
\centering
 \includegraphics[width=14cm]{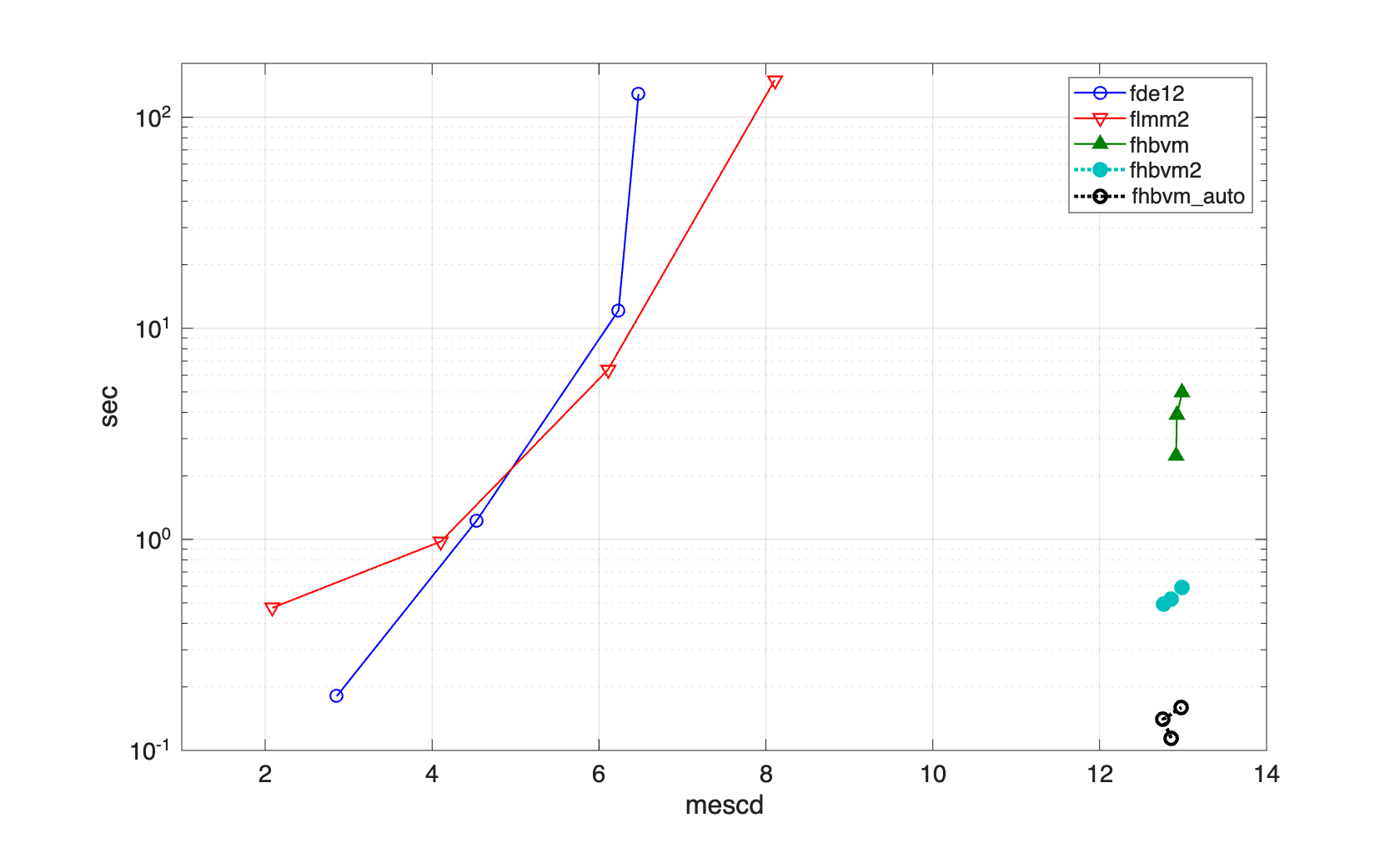}
 \caption{WPD for Problem \eqref{prob9}.}
 \label{fig9}
 \end{figure}

 This is a fractional version of the Brusselator problem:
 \begin{equation}\label{prob9}
 y_1\espo{0.7}=1-4y_1+y_1^2y_2,\qquad y_2\espo{0.7}=3y_1-y_1^2y_2,\qquad t\in[0,200], \qquad y(0) = (1.2,\,2.8)^\top.
 \end{equation}
 As in the ODE case, its solution approaches a limit cycle. Therefore, a graded mesh is useful close to the origin, whereas a uniform mesh is more appropriate for the subsequent integration, and the code \fhbvm\, correctly selects this option. For \fhbvm\, we use the same values ${\tt N}=200,250,300$, used for the code {\tt fhbvm2}. The obtained results are depicted in Figure~\ref{fig9}: from them, one clearly derives that the codes based on high-order FHBVMs are the most efficient and, among them, the new code is the best one. 
 
 \subsubsection*{Problem~10 from \cite{FDETestset}}
\begin{figure}
\centering
 \includegraphics[width=14cm]{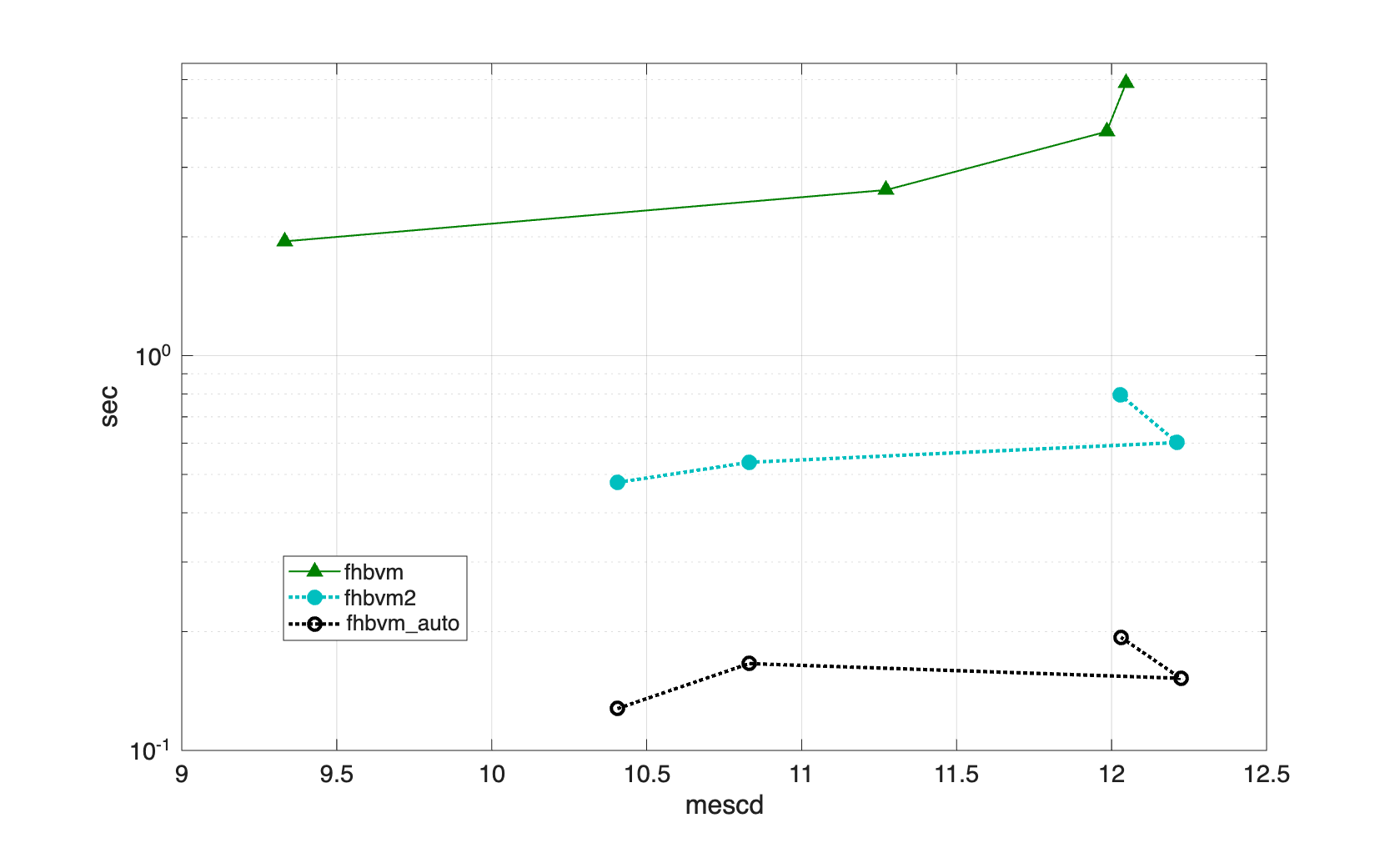}
 \caption{WPD for Problem \eqref{prob10}.}
 \label{fig10}
 \end{figure}

 The last problem is a fractional version of the Van der Pol problem:
 \begin{equation}\label{prob10}
 y_1\espo{0.9}=y_2,\qquad y_2\espo{0.9}=-y_1-10y_2(y_1^2-1), \qquad t\in[0,30],\qquad y(0)=(0,\,-2)^\top.
 \end{equation}
 Alike the ODE case, its solution approaches a limit cycle, thus tending to become periodic. For this problem, the results for {\tt fde12} and {\tt flmm2} are not displayed in the WPD because of performance issues, as also reported in \cite{FDETestset}.  
 For \fhbvm\, we use the same values ${\tt N}= 200,250,300,350$, used for the code {\tt fhbvm2}. The obtained results are depicted in Figure~\ref{fig10}: from them one clearly realizes that the new code is the most efficient.
 
\section{Conclusions}\label{fine}

In this paper, we have recalled the main facts concerning the family of Runge-Kutta-type methods, for numerically solving FDE-IVPs of Caputo type, named Fractional HBVMs (FHBVMs). We have also shown that the methods can be used as spectrally accurate methods in time and, in turn, this allows the implementation of an {\em automatic} mixed-mesh strategy for solving the problem at hand. In particular, a possible initial graded mesh, aimed at coping with the non-smoothness of the vector field at the initial point, is combined with a subsequent uniform one. The mesh strategy is {\em automatic} in the sense that the parameters of the graded mesh are automatically determined and, moreover, the possibility of using a pure uniform mesh, when the vector field is everywhere smooth, is also assessed without any user input. This fact simplifies the interface of the new code, w.r.t. the previous one, {\tt fhbvm2}, implementing a mixed-mesh strategy tuned by the user. This also improves on the first code based on FHBVMs, {\tt fhbvm}, which was able to use either a graded mesh, or a uniform one, but not both of them. A number of numerical tests on the FDE-Testset \cite{FDETestset} clearly show the effectiveness of the new code.
As a result, the code \fhbvm\, replaces both the older ones, {\tt fhbvm} and {\tt fhbvm2}, which will no longer be maintained. 

We would like to mention that, as a future development, which can be foreseen from the results in this paper, a variable mesh strategy of the methods will also be considered, in the actual implementation of high-order FHBVMs.

\paragraph*{Data availability.} The code \fhbvm\, is available at the URL \cite{fhbvm}.
 
\paragraph*{\bf Acknowledgements.} The first three authors are members of the ``Gruppo Nazionale per il Calcolo Scientifico-Istituto Nazionale di Alta Matematica (GNCS-INdAM)''. The last author is supported by the Estonian Research Council grant KOHTO33 and the Estonian Research Council grant PSG1373.

\paragraph*{Declarations.} The authors declare no conflict of interest.

\end{document}